\documentclass[11pt,a4paper]{article}

\usepackage[a4paper,margin=2.5cm]{geometry}
\usepackage[utf8]{inputenc}
\usepackage[T1]{fontenc}
\usepackage{lmodern}
\usepackage[english]{babel}

\usepackage{amsmath,amssymb,amsthm,amsfonts}
\usepackage{booktabs}
\usepackage{latexsym}
\usepackage{xcolor}
\usepackage[colorlinks=true,linkcolor=blue,citecolor=blue,urlcolor=blue]{hyperref}

\theoremstyle{plain}
\numberwithin{equation}{section}
\newtheorem{thm}{Theorem}[section]
\newtheorem{theorem}[thm]{Theorem}

\newtheorem{proposition}[thm]{Proposition}
\newtheorem{corollary}[thm]{Corollary}

\theoremstyle{definition}
\newtheorem{definition}[thm]{Definition}

\numberwithin{table}{section}
\numberwithin{figure}{section}

\title{Scaling Stirling Transforms: Semigroup Structure and Fibonacci Polynomials}

\author{
  Ayhan Dil and Nihal G\"um\"u\c{s}ba\c{s}\thanks{Email address: \href{mailto:nihalgumusbas@akdeniz.edu.tr}{nihalgumusbas@akdeniz.edu.tr}}\\
  \small Department of Mathematics, Akdeniz University, Antalya, T\"urkiye
}

\date{}

\begin{document}

\maketitle

\begin{abstract}
We consider a family of scaling Stirling numbers arising from the dilation of falling factorials. The associated sequence transforms satisfy a composition law with respect to the scaling parameter, which is also described through a matrix factorization involving the classical Stirling matrices. We establish the corresponding exponential generating-function relation and discuss connections with Lah numbers and the Stirling numbers of the first kind. We then study the scaling exponential polynomials and obtain several recurrence, connection, and operational formulas. Finally, we apply the scaling Stirling transform to the Fibonacci and Lucas sequences. The resulting polynomial families are examined through their exponential generating functions, Binet-type representations, and some special values of the scaling parameter.
\end{abstract}



\section{Introduction}

The Stirling numbers of the first and second kinds provide the connection coefficients between ordinary powers and falling factorials. Denoting the signed Stirling numbers of the first kind by $s(n,k)$ and the Stirling numbers of the second kind by $S(n,k)$, we have
\[
x^{\underline n}=\sum_{k=0}^n s(n,k)x^k,
\qquad
x^n=\sum_{k=0}^n S(n,k)x^{\underline k},
\]
where $x^{\underline n}=x(x-1)\cdots(x-n+1)$. These relations also give the classical Stirling transform and its inverse, which are frequently used in combinatorics and the study of number sequences (see \cite{Comtet, GKP, RO}).

A parameter-dependent version of these connection coefficients can be obtained by replacing $x$ with $\lambda x$ in the falling factorial. We consider the coefficients $\mathfrak{S}_\lambda(n,k)$ defined by
\[
(\lambda x)^{\underline n}
=\sum_{k=0}^n \mathfrak{S}_\lambda(n,k)x^{\underline k},
\]
or equivalently by the exponential generating function
\[
\frac{((1+t)^\lambda-1)^k}{k!}
=\sum_{n=k}^{\infty}\mathfrak{S}_\lambda(n,k)\frac{t^n}{n!}.
\]

Here $\lambda$ is a complex parameter. At $\lambda=1$, these coefficients reduce to $\delta_{n,k}$, while the classical Stirling numbers of the second kind occur as their leading coefficients in $\lambda$. The coefficients $\mathfrak{S}_\lambda(n,k)$ belong to the general class of Stirling numbers studied by Hsu and Shiue \cite{HP}. In their notation, they correspond to the specialization
\[
\mathfrak{S}_\lambda(n,k)
=\lambda^k\mathfrak S(n,k;1,\lambda,0),
\qquad \lambda\ne0.
\]

Convolution identities involving the generalized Stirling numbers of Hsu and Shiue and degenerate Bernoulli polynomials were also investigated by Komatsu and Young \cite{Komatsu}.

Our interest is in the associated sequence transform and its applications. For a sequence $a=(a_n)_{n\ge0}$, define
\[
(\mathcal L_\lambda a)_n
=\sum_{k=0}^n \mathfrak{S}_\lambda(n,k)a_k.
\]

The corresponding exponential generating function is obtained from that of $a$ by the substitution $t\mapsto(1+t)^\lambda-1$. This substitution satisfies a multiplicative composition law, which leads to
\[
\mathcal L_\lambda\circ\mathcal L_\mu
=\mathcal L_{\lambda\mu}.
\]

Other parameter-dependent sequence transforms with semigroup properties have been studied, including binomially interpolated operators \cite{ABCM, BCM} and the binomial-convolution transforms considered by Verwee \cite{V}. In contrast to the latter, which act on exponential generating functions by multiplication by an exponential factor, the present transform acts by composition with a parameter-dependent substitution.

We examine this family through its connection coefficients, matrix representation, and exponential generating functions. The matrix factorization involving the classical Stirling matrices gives another description of the composition and inversion laws. We also consider a related unsigned Stirling convolution, which leads to scaling Lah numbers, and obtain identities involving the Stirling numbers of the first kind.

The scaling exponential polynomials are then studied in connection with the classical Bell polynomials. We establish their generating functions, connection formulas, and several operational identities. Finally, the transform is applied to the Fibonacci and Lucas sequences. This gives polynomial families in the scaling parameter, together with explicit formulas for certain parameter values and Binet-type representations in terms of the scaling exponential polynomials. While Djemmada et al.\ in \cite{Djemmada} investigated the classical Stirling transforms of shifted Fibonacci and Lucas sequences, our work extends this line of investigation to parameter-dependent Stirling transforms, emphasizing their semigroup structure and the resulting polynomial identities.

\section{Scaling Stirling Numbers and Their Algebraic Structure}
In this section, we investigate the fundamental algebraic properties of the scaling Stirling numbers, including their recurrence relations, connection formulas, matrix representations, and composition laws.

\subsection{Connection Coefficients and Recurrence Relations}
We begin by establishing a triangular recurrence for the scaling Stirling numbers and examining their role as connection coefficients for the dilation of falling factorials.

Although the following recurrence is a special case of the general recurrence established by Hsu and Shiue \cite{HP}, we provide a direct proof based on the defining exponential generating function for the sake of completeness.

\begin{proposition}
For every $\lambda\in\mathbb{C}$ and $n,k\geq 0$, the scaling Stirling numbers of the second kind satisfy the triangular recurrence
\begin{equation}
\mathfrak{S}_\lambda(n+1,k)
=(\lambda k-n)\mathfrak{S}_\lambda(n,k)
+\lambda \mathfrak{S}_\lambda(n,k-1).
\label{eq:scaling-stirling-recurrence}
\end{equation}
Here $\mathfrak{S}_\lambda(0,0)=1$, and $\mathfrak{S}_\lambda(n,k)=0$ whenever $k<0$ or $k>n$.
\end{proposition}

\begin{proof}
Recall that
\[
\frac{q_\lambda(t)^k}{k!}
=\sum_{n=k}^{\infty}
\mathfrak{S}_\lambda(n,k)\frac{t^n}{n!},
\qquad
q_\lambda(t)=(1+t)^\lambda-1.
\]
Since $(1+t)q_\lambda'(t)=\lambda\bigl(1+q_\lambda(t)\bigr)$, differentiation gives, for $k\geq1$,
\[
(1+t)\frac{d}{dt}
\left(\frac{q_\lambda(t)^k}{k!}\right)
=
\lambda k\frac{q_\lambda(t)^k}{k!}
+\lambda\frac{q_\lambda(t)^{k-1}}{(k-1)!}.
\]
Substituting the corresponding exponential generating functions, we obtain
\[
\begin{aligned}
&\sum_{n\geq0}
\bigl(\mathfrak{S}_\lambda(n+1,k)
+n\mathfrak{S}_\lambda(n,k)\bigr)\frac{t^n}{n!}\\
&\qquad=
\sum_{n\geq0}
\bigl(\lambda k\mathfrak{S}_\lambda(n,k)
+\lambda \mathfrak{S}_\lambda(n,k-1)\bigr)
\frac{t^n}{n!}.
\end{aligned}
\]
Comparing coefficients of $t^n/n!$ yields \eqref{eq:scaling-stirling-recurrence}. The case $k=0$ follows from the initial conditions.
\end{proof}

The following proposition motivates the term ``scaling''. Namely, these numbers are the connection coefficients of the dilation $x\mapsto \lambda x$ in the falling-factorial basis. In other words, $\mathfrak{S}_{\lambda}(n,k)$ is defined by expanding $(\lambda x)^{\underline{n}}$ again in the basis $(x^{\underline{k}})$. Thus the parameter $\lambda$ is not merely a deformation parameter; it acts as a genuine scaling factor.

\begin{proposition}
For a complex parameter $\lambda$, we have
\begin{equation}
(\lambda x)^{\underline{n}}=\sum_{k=0}^{n}\mathfrak{S}_{\lambda}(n,k) x^{\underline{k}}.  \label{fbaz}
\end{equation}
\end{proposition}

\begin{proof}
Applying the generalized binomial theorem and substituting $q_\lambda(t)=(1+t)^\lambda-1$, we obtain
\[
(1+t)^{\lambda x}=\sum_{k=0}^{\infty}x^{\underline{k}}\frac{\left(q_{\lambda}(t)\right)^{k}}{k!}.
\]
On the other hand, expanding $(1+t)^{\lambda x}$ using the generalized binomial theorem and comparing coefficients yields the desired result.
\end{proof}

Now as a result we can express the scaling Stirling numbers of the second kind in terms of the classical Stirling numbers of the first and second kind.

\begin{corollary}
The scaling Stirling numbers of the second kind can be expressed in the following form:
\begin{equation} \label{slambdaS}
\mathfrak{S}_{\lambda}(n,k) =\sum_{m=k}^{n}s(n,m)\lambda^{m}S(m,k).
\end{equation}
\end{corollary}

\begin{proof}
Utilizing equations for $x^{\underline n}$ and $x^{n}$ we write
\begin{align*}
(\lambda x)^{\underline{n}} &=\sum_{m=0}^{n}s(n,m)\lambda^{m}x^{m} \\
&=\sum_{k=0}^{n}\left( \sum_{m=k}^{n}s(n,m)\lambda^{m}S(m,k) \right) x^{\underline{k}}.
\end{align*}
Comparing this expansion with \eqref{fbaz} gives the required connection formula.
\end{proof}

\begin{proposition}
Let $\Delta$ denote the forward difference operator, defined by
\[
\Delta f(x)=f(x+1)-f(x).
\]
For every $\lambda\in\mathbb{C}$ and $0\leq k\leq n$, the scaling Stirling numbers satisfy
\[
\mathfrak{S}_\lambda(n,k)
=\frac{1}{k!}
\left.
\Delta^k(\lambda x)^{\underline{n}}
\right|_{x=0}.
\]
Equivalently,
\[
\mathfrak{S}_\lambda(n,k)
=\frac{1}{k!}
\sum_{j=0}^{k}(-1)^{k-j}
\binom{k}{j}
(\lambda j)^{\underline{n}}.
\]
\end{proposition}

\begin{proof}
Recall the connection formula
\[
(\lambda x)^{\underline{n}}
=\sum_{j=0}^{n}
\mathfrak{S}_\lambda(n,j)x^{\underline{j}}.
\]
Applying $\Delta^k$ to both sides yields
\[
\Delta^k(\lambda x)^{\underline{n}}
=\sum_{j=0}^{n}
\mathfrak{S}_\lambda(n,j)\Delta^k x^{\underline{j}}.
\]
Since
\[
\left.\Delta^k x^{\underline{j}}\right|_{x=0}
=k!\,\delta_{k,j},
\]
setting $x=0$ gives
\[
\left.
\Delta^k(\lambda x)^{\underline{n}}
\right|_{x=0}
=k!\mathfrak{S}_\lambda(n,k).
\]
This proves the first identity. The second follows from the standard formula
\[
\Delta^k f(0)
=\sum_{j=0}^{k}(-1)^{k-j}
\binom{k}{j}f(j).
\]
\end{proof}

\subsection{Semigroup Structure and Matrix Representation}
We next investigate the composition properties of the scaling Stirling transform and show how its matrix factorization provides a natural explanation of the associated semigroup structure and inversion formulas.

\begin{definition}
For a given sequence $a=(a_n)_{n\ge0}$, the \textit{scaling Stirling transform} of the second kind is defined by
\[
(\mathcal{L}_{\lambda}a)_{n}:=\sum_{k=0}^{n}\mathfrak{S}_{\lambda}(n,k) a_{k}.
\]
\end{definition}

To establish the closure of this operator, we first need the following proposition.

\begin{proposition}\label{prop:carpim}
\begin{equation}\label{ssp}
\sum_{k=j}^{n}\mathfrak{S}_{\lambda}(n,k)\mathfrak{S}_{\mu}(k,j) =\mathfrak{S}_{\lambda \mu}(n,j).
\end{equation}
\end{proposition}

\begin{proof}
Consider
\[
\frac{\left(q_{\mu}(t)\right)^{j}}{j!}=\sum_{k\geq j}\mathfrak{S}_{\mu}(k,j)\frac{t^{k}}{k!},
\]
where $q_{\mu}(t)=(1+t)^{\mu}-1$. By applying the change of variable $t\rightarrow q_{\lambda}(t)$ and considering
\[
q_{\mu}\left(q_{\lambda}(t)\right) =(1+t)^{\lambda \mu}-1=q_{\lambda \mu}(t),
\]
we get
\begin{align*}
\frac{\left(q_{\lambda \mu}(t)\right)^{j}}{j!}
&=\sum_{k\geq j}\mathfrak{S}_{\mu}(k,j)\frac{\left(q_{\lambda}(t)\right)^{k}}{k!} \\
&=\sum_{n\geq j}\left( \sum_{k=j}^{n}\mathfrak{S}_{\mu}(k,j)\mathfrak{S}_{\lambda}(n,k) \right) \frac{t^{n}}{n!}.
\end{align*}
If we rewrite the left-hand side using the definition of the generating function, comparing coefficients gives the desired result.
\end{proof}

For $\lambda=0$, the operator $\mathcal{L}_{0}$ is not the zero operator. It maps a sequence $(a_{0},a_{1},a_{2},a_{3},\ldots)$ to $(a_{0},0,0,0,\ldots)$. Hence it is a projection onto the constant term. This operator is not invertible. Therefore, the full family with $\lambda\in\mathbb C$ forms a commutative monoid under composition, but not a group. We now establish the composition law for the scaling Stirling transforms.

\begin{theorem}
The operator $\mathcal{L}_{\lambda}$ has the following closure property:
\[
\mathcal{L}_{\lambda}\circ \mathcal{L}_{\mu}=\mathcal{L}_{\lambda \mu}.
\]
\end{theorem}

\begin{proof}
The proof follows from Proposition \ref{prop:carpim} by applying the defining relation of the scaling Stirling transform and interchanging the order of summation:
\begin{align*}
\bigl(\mathcal{L}_{\lambda}(\mathcal{L}_{\mu}a)\bigr)_{n}
&=\sum_{k=0}^{n}\mathfrak{S}_{\lambda}(n,k)(\mathcal{L}_{\mu}a)_{k} \\
&=\sum_{j=0}^{n}a_{j}\sum_{k=j}^{n}\mathfrak{S}_{\lambda}(n,k)\mathfrak{S}_{\mu}(k,j) \\
&=\sum_{j=0}^{n}\mathfrak{S}_{\lambda \mu}(n,j)a_{j}=(\mathcal{L}_{\lambda \mu}a)_{n}.
\end{align*}
\end{proof}

The scaling Stirling transforms satisfy $\mathcal{L}_{\lambda}\circ \mathcal{L}_{\mu}=\mathcal{L}_{\lambda \mu}$, which is precisely the multiplicative law of the scaling parameters. This semigroup law is another reason why the term \textbf{``scaling''} is natural.

Note that for $\lambda \neq 0$,
\[
(\mathcal{L}_{\lambda})^{-1}=\mathcal{L}_{\lambda^{-1}}.
\]
Also, for any integer $m\neq 0$, we have
\[
\mathcal{L}_{\lambda}^{m}=\mathcal{L}_{\lambda^{m}}.
\]

If desired, we can also transform this multiplicative group structure into an additive group structure. For suitable real parameters $r$ and $s$, the substitution $\lambda \rightarrow e^{r}$ gives
\[
\mathcal{L}_{e^{r}}\circ \mathcal{L}_{e^{s}}=\mathcal{L}_{e^{r}e^{s}}=\mathcal{L}_{e^{r+s}}.
\]
Hence by defining $V_{r}=\mathcal{L}_{e^{r}}$, we can write
\[
V_{r}\circ V_{s}=V_{r+s} \qquad \text{and} \qquad V_{r}^{m}=V_{mr}.
\]
Thus the exponential reparameterization converts the multiplicative semigroup of $\mathcal{L}_{\lambda}$ into an additive semigroup of $V_{r}$.

To better understand the scaling Stirling transform and, above all, to make the proofs of these properties easier to see, we now introduce the \textit{matrix representation}. The identity \eqref{slambdaS} plays a key role in the transition to the matrix representation.

Let $[s]$ and $[S]$ denote the infinite lower-triangular matrices of the classical Stirling numbers of the first and second kinds, respectively:
\[
[s] = [s(n,m)]_{n,m\geq 0}
=\begin{pmatrix}
s(0,0) & 0 & 0 & 0 & \cdots \\
0 & s(1,1) & 0 & 0 & \cdots \\
0 & s(2,1) & s(2,2) & 0 & \cdots \\
0 & s(3,1) & s(3,2) & s(3,3) & \cdots \\
\vdots & \vdots & \vdots & \vdots & \ddots
\end{pmatrix}
\]
and
\[
[S] = [S(n,m)]_{n,m\geq 0}
=\begin{pmatrix}
S(0,0) & 0 & 0 & 0 & \cdots \\
0 & S(1,1) & 0 & 0 & \cdots \\
0 & S(2,1) & S(2,2) & 0 & \cdots \\
0 & S(3,1) & S(3,2) & S(3,3) & \cdots \\
\vdots & \vdots & \vdots & \vdots & \ddots
\end{pmatrix}.
\]

Since the signed Stirling numbers of the first kind and the Stirling numbers of the second kind are inverse connection coefficients, we have
\[
[s][S]=[S][s]=I.
\]

For $\lambda\in\mathbb{C}$, define the diagonal scaling matrix
\[
[D_{\lambda}]
=
\operatorname{diag}(1,\lambda,\lambda^{2},\lambda^{3},\ldots)
=
\begin{pmatrix}
1 & 0 & 0 & 0 & \cdots\\
0 & \lambda & 0 & 0 & \cdots\\
0 & 0 & \lambda^{2} & 0 & \cdots\\
0 & 0 & 0 & \lambda^{3} & \cdots\\
\vdots & \vdots & \vdots & \vdots & \ddots
\end{pmatrix}.
\]

We also write $[\mathfrak{S}_{\lambda}] = \bigl(\mathfrak{S}_{\lambda}(n,k)\bigr)_{n,k\geq0}$, so that
\[
[\mathfrak{S}_{\lambda}]
=
\begin{pmatrix}
\mathfrak{S}_{\lambda}(0,0) & 0 & 0 & 0 & \cdots\\
\mathfrak{S}_{\lambda}(1,0) & \mathfrak{S}_{\lambda}(1,1) & 0 & 0 & \cdots\\
\mathfrak{S}_{\lambda}(2,0) & \mathfrak{S}_{\lambda}(2,1) & \mathfrak{S}_{\lambda}(2,2) & 0 & \cdots\\
\mathfrak{S}_{\lambda}(3,0) & \mathfrak{S}_{\lambda}(3,1) & \mathfrak{S}_{\lambda}(3,2) & \mathfrak{S}_{\lambda}(3,3) & \cdots\\
\vdots & \vdots & \vdots & \vdots & \ddots
\end{pmatrix}.
\]

The preceding connection formula can now be expressed as a matrix factorization.

\begin{proposition}
The matrix of the scaling Stirling numbers of the second kind admits the factorization
\[
[\mathfrak{S}_{\lambda}] = [s][D_{\lambda}][S].
\]
\end{proposition}

\begin{proof}
The $(n,k)$-entry of $[s][D_{\lambda}][S]$ is
\[
\sum_{m=k}^{n} s(n,m)\lambda^{m}S(m,k).
\]
By equation \eqref{slambdaS}, this expression equals $\mathfrak{S}_\lambda(n,k)$, which completes the proof.
\end{proof}

The connection between lower-triangular matrices and the composition of generating functions is also central to the theory of Riordan arrays \cite{SGWW,S}. In particular, for $\lambda\neq 0$, the matrix $[\mathfrak{S}_\lambda]$ can be viewed as an exponential Riordan array of the form $(1,q_\lambda(t))$, where $q_\lambda(t)=(1+t)^\lambda-1$. Indeed, its $k$th column has exponential generating function
\[
\sum_{n=k}^{\infty}\mathfrak{S}_\lambda(n,k)\frac{t^n}{n!}
= \frac{q_\lambda(t)^k}{k!}.
\]

This factorization shows that the scaling Stirling matrix is obtained by conjugating the diagonal scaling matrix $D_{\lambda}$ by the classical Stirling matrices. Thus, the action of the scaling parameter is diagonal in the basis determined by the Stirling correspondence.

As an immediate consequence, the special case $\lambda=1$ gives
\[
[\mathfrak{S}_{1}] = [s][D_{1}][S] = [s][S] = I,
\]
which is consistent with $\mathfrak{S}_{1}(n,k)=\delta_{n,k}$.

The matrix factorization also provides an alternative and immediate derivation of the composition law obtained in the previous section. Indeed, the diagonal matrices satisfy $[D_{\lambda}][D_{\mu}] = [D_{\lambda\mu}]$. Therefore,
\begin{align*}
[\mathfrak{S}_{\lambda}][\mathfrak{S}_{\mu}]
&= \bigl([s][D_{\lambda}][S]\bigr)\bigl([s][D_{\mu}][S]\bigr)\\
&= [s][D_{\lambda}]\bigl([S][s]\bigr)[D_{\mu}][S]\\
&= [s][D_{\lambda}][D_{\mu}][S]\\
&= [s][D_{\lambda\mu}][S]\\
&= [\mathfrak{S}_{\lambda\mu}].
\end{align*}

Hence, the matrix representation gives another proof of the composition law $\mathcal{L}_{\lambda}\circ \mathcal{L}_{\mu} = \mathcal{L}_{\lambda\mu}$. Equivalently, at the level of matrix entries,
\[
\sum_{k=j}^{n}\mathfrak{S}_{\lambda}(n,k)\mathfrak{S}_{\mu}(k,j)
= \mathfrak{S}_{\lambda\mu}(n,j).
\]

Thus, the multiplicative law of the scaling parameters is directly reflected in the multiplication of the corresponding scaling Stirling matrices.

The same representation also gives a simple description of iterated transforms. For every positive integer $m$,
\[
[\mathfrak{S}_{\lambda}]^{m} = [\mathfrak{S}_{\lambda^{m}}],
\]
and consequently $\mathcal{L}_{\lambda}^{m} = \mathcal{L}_{\lambda^{m}}$.

For $\lambda\neq0$, the diagonal matrix $D_{\lambda}$ is invertible and $[D_{\lambda}]^{-1} = [D_{\lambda^{-1}}]$. Since $[s]^{-1}=[S]$ and $[S]^{-1}=[s]$, we obtain
\begin{align*}
[\mathfrak{S}_{\lambda}]^{-1}
&= \bigl([s][D_{\lambda}][S]\bigr)^{-1}\\
&= [s][D_{\lambda}]^{-1}[S]\\
&= [s][D_{\lambda^{-1}}][S]\\
&= [\mathfrak{S}_{\lambda^{-1}}].
\end{align*}

Therefore, $\mathcal{L}_{\lambda}^{-1} = \mathcal{L}_{\lambda^{-1}}$ for $\lambda\neq0$.

Consequently, the matrix representation not only makes the structure of the scaling Stirling coefficients transparent, but also provides a direct algebraic explanation of the composition and inversion laws of the associated transforms. In particular, the nonzero scaling parameters give a family of mutually invertible lower-triangular matrices whose multiplication mirrors the multiplicative structure of the parameter set.

\section{Generating Functions and Related Transforms}
In this section, we describe the scaling Stirling transform's action on exponential generating functions and consider some applications to classical number sequences.

\subsection{Exponential Generating Functions}

Let $a=(a_n)_{n\geq0}$ be a sequence with exponential generating function
\[
\widehat{A}(t) = \sum_{n=0}^{\infty}a_n\frac{t^n}{n!}.
\]
For a fixed parameter $\lambda$, let
\[
b_n=(\mathcal{L}_\lambda a)_n = \sum_{k=0}^{n}\mathfrak{S}_{\lambda}(n,k)a_k,
\]
and denote the exponential generating function of the transformed sequence by
\[
\widehat{B}(t) = \sum_{n=0}^{\infty}b_n\frac{t^n}{n!}.
\]

The action of the scaling Stirling transform on exponential generating functions is described by a simple substitution.

\begin{theorem}
Let $b_n=(\mathcal{L}_\lambda a)_n$. Then
\[
\widehat{B}(t) = \widehat{A}\bigl((1+t)^\lambda-1\bigr).
\]
\end{theorem}

\begin{proof}
By the definition of the scaling Stirling transform,
\[
b_n = \sum_{k=0}^{n}\mathfrak{S}_{\lambda}(n,k)a_k.
\]
Therefore,
\begin{align*}
\widehat{B}(t)
&= \sum_{k=0}^{\infty} a_k \sum_{n=k}^{\infty} \mathfrak{S}_{\lambda}(n,k) \frac{t^n}{n!}
= \sum_{k=0}^{\infty}a_k\frac{\bigl((1+t)^\lambda-1\bigr)^k}{k!}
= \widehat{A}\bigl((1+t)^\lambda-1\bigr).
\end{align*}
This proves the result.
\end{proof}

The preceding theorem gives a generating-function interpretation of the composition law established earlier. Indeed, since
\[
q_\mu(q_\lambda(t)) = (1+t)^{\lambda\mu}-1 = q_{\lambda\mu}(t),
\]
successive applications of $\mathcal{L}_\mu$ and $\mathcal{L}_\lambda$ correspond to the successive substitutions $t\longmapsto q_\lambda(t)\longmapsto q_\mu(q_\lambda(t))$, and therefore reproduce the relation $\mathcal{L}_\lambda\circ \mathcal{L}_\mu = \mathcal{L}_{\lambda\mu}$.

For $\lambda=1$, we have $q_1(t)=t$, and consequently $\widehat{B}(t)=\widehat{A}(t)$, in agreement with the identity $\mathcal{L}_1=I$.

Thus, the scaling Stirling transform may be viewed equivalently through its matrix factorization or through composition of exponential generating functions with the substitution $t\longmapsto (1+t)^\lambda-1$.

\subsection{Scaling Lah Numbers}
We next consider an unsigned Stirling convolution leading to the scaling Lah numbers and investigate their generating functions and relationship with the scaling Stirling numbers.

There is a closely related convolution obtained by replacing the signed Stirling numbers $s(n,m)$ by the unsigned Stirling numbers of the first kind $\begin{bmatrix}n\\m\end{bmatrix}$. This unsigned version leads naturally to the Lah numbers.

For $\lambda\in\mathbb{C}$, define the \emph{scaling Lah numbers} $\ell_\lambda(n,k)$ by Stirling convolution:
\[
\ell_{\lambda}(n,k)
:= \sum_{m=k}^{n} \begin{bmatrix}n\\m\end{bmatrix} \lambda^m \begin{Bmatrix}m\\k\end{Bmatrix},
\qquad 0\leq k\leq n.
\]
The corresponding transformation of a sequence $a=(a_n)_{n\geq0}$ is called the \emph{scaling Lah transform} and is defined by
\[
(\mathcal{H}_{\lambda}a)_n := \sum_{k=0}^{n}\ell_{\lambda}(n,k)a_k.
\]

\begin{proposition}
The exponential generating function of the scaling Lah numbers is given by
\[
\sum_{n=k}^{\infty} \ell_{\lambda}(n,k) \frac{t^n}{n!}
= \frac{\bigl((1-t)^{-\lambda}-1\bigr)^k}{k!}.
\]
\end{proposition}

\begin{proof}
Recall that the unsigned Stirling numbers of the first kind satisfy
\[
\sum_{n=m}^{\infty} \begin{bmatrix}n\\m\end{bmatrix}\frac{t^n}{n!}
= \frac{(-\ln(1-t))^m}{m!}.
\]
Hence, by the definition of $\ell_\lambda(n,k)$,
\begin{align*}
\sum_{n=k}^{\infty}\ell_\lambda(n,k)\frac{t^n}{n!}
&= \sum_{m=k}^{\infty} \lambda^m\begin{Bmatrix}m\\k\end{Bmatrix}
\sum_{n=m}^{\infty} \begin{bmatrix}n\\m\end{bmatrix}\frac{t^n}{n!}\\
&= \sum_{m=k}^{\infty} \begin{Bmatrix}m\\k\end{Bmatrix}
\frac{(-\lambda\ln(1-t))^m}{m!}\\
&= \frac{\bigl((1-t)^{-\lambda}-1\bigr)^k}{k!}.
\end{align*}
This completes the proof.
\end{proof}

In the special case $\lambda=1$ the scaling Lah numbers reduce to the classical unsigned Lah numbers $\ell(n,k)$, given by
\[
\ell_{1}(n,k)=\ell(n,k)=\frac{n!}{k!}\binom{n-1}{k-1}, \qquad 1\leq k\leq n.
\]
Moreover, the connection with the rising factorial is given by $\ell_\lambda(n,1)=\lambda(\lambda+1)\cdots(\lambda+n-1)$.

The scaling Lah transform is closely related to the semigroup of scaling Stirling transforms. The following proposition describes this relation.

\begin{proposition}
Let $\mathcal{H}_\lambda$ and $\mathcal{L}_\mu$ denote the scaling Lah and scaling Stirling transforms, respectively. For all $\lambda,\mu\in\mathbb{C}$, we have
\[
\mathcal{H}_\lambda\circ \mathcal{L}_\mu=\mathcal{H}_{\lambda\mu}.
\]
In particular,
\[
\ell_\lambda(n,k) =\sum_{j=k}^{n}\ell_1(n,j)\mathfrak{S}_\lambda(j,k).
\]
\end{proposition}

\begin{proof}
Let $a=(a_n)_{n\geq0}$ have exponential generating function $\widehat A(t)$. Set
\[
q_\mu(t)=(1+t)^\mu-1, \qquad h_\lambda(t)=(1-t)^{-\lambda}-1.
\]
By the generating-function representations of the two transforms, we obtain
\begin{align*}
\widehat{\mathcal{H}_\lambda(\mathcal{L}_\mu a)}(t)
&= \widehat{\mathcal{L}_\mu a}(h_\lambda(t))\\
&= \widehat A(q_\mu(h_\lambda(t)))\\
&= \widehat A\bigl((1-t)^{-\lambda\mu}-1\bigr)\\
&= \widehat{\mathcal{H}_{\lambda\mu}a}(t).
\end{align*}
Hence $\mathcal{H}_\lambda\circ \mathcal{L}_\mu=\mathcal{H}_{\lambda\mu}$. Taking $\lambda=1$ gives $\mathcal{H}_1\circ \mathcal{L}_\mu=\mathcal{H}_\mu$. The coefficient identity follows by expressing this operator relation in matrix form.
\end{proof}

Thanks to the following proposition we can state scaling Lah numbers in terms of scaling Stirling numbers.

\begin{proposition}
For $1\le k\le n$,
\[
\ell_\lambda(n,k)=(-1)^n\mathfrak{S}_{-\lambda}(n,k),
\]
and specially for $\lambda=1$,
\begin{equation}\label{lah-1}
\mathfrak{S}_{-1}(n,k) = (-1)^n\frac{n!}{k!}\binom{n-1}{k-1}.
\end{equation}
\end{proposition}

\begin{proof}
This fact is an immediate result of the definitions:
\begin{align*}
\mathfrak{S}_{-\lambda}(n,k)
&= \sum_{j=k}^{n}s(n,j)(-\lambda)^j S(j,k)\\
&= \sum_{j=k}^{n}(-1)^{n-j}\begin{bmatrix}n\\j\end{bmatrix}(-1)^j\lambda^j S(j,k)\\
&= (-1)^n\ell_\lambda(n,k).
\end{align*}
\end{proof}

The scaling Lah numbers can also be interpreted as connection coefficients between the scaled rising factorials and the falling factorials, as shown in the following proposition.

\begin{proposition}
For every $\lambda\in\mathbb{C}$ and $n\geq 0$, the scaling Lah numbers satisfy the connection formula
\[
(\lambda x)^{\overline{n}} =\sum_{k=0}^{n}\ell_\lambda(n,k)x^{\underline{k}}.
\]
Here $x^{\overline{n}}$ and $x^{\underline{n}}$ denote the rising and falling factorials, respectively.
\end{proposition}

\begin{proof}
Using the identity $(\lambda x)^{\overline{n}} = (-1)^n(-\lambda x)^{\underline{n}}$ and the connection formula for the scaling Stirling numbers, we obtain
\begin{align*}
(\lambda x)^{\overline{n}}
&= (-1)^n(-\lambda x)^{\underline{n}}\\
&= (-1)^n\sum_{k=0}^{n}\mathfrak{S}_{-\lambda}(n,k)x^{\underline{k}}\\
&= \sum_{k=0}^{n}\ell_\lambda(n,k)x^{\underline{k}},
\end{align*}
where the last equality follows from $\ell_\lambda(n,k)=(-1)^n\mathfrak{S}_{-\lambda}(n,k)$.
\end{proof}

\subsection{Eigenvalue Relations and Applications}
We illustrate the generating-function method by examining the action of the scaling Stirling transform on columns of the classical Stirling numbers of the first kind, leading to eigenvalue relations and identities involving harmonic numbers.

One of the most natural families for the scaling Stirling transform is formed by the columns of the signed Stirling numbers of the first kind. For each fixed $k$, consider the sequence $a=(a_n)_{n\ge0}=s(n,k)$. Its exponential generating function is
\[
\widehat{A}(t) = \frac{\ln^k(1+t)}{k!} = \sum_{n\geq k}s(n,k)\frac{t^n}{n!}.
\]

Applying the generating-function relation established in Subsection 3.1, we obtain
\[
\widehat{B}(t) = \frac{\ln^k\bigl(1+(1+t)^{\lambda}-1\bigr)}{k!} = \frac{\lambda^k\ln^k(1+t)}{k!}.
\]

This leads to the following eigenvalue-type relation.

\begin{proposition}\label{Ls_1}
For every fixed nonnegative integer $k$,
\[
\mathcal{L}_{\lambda}\bigl(s(n,k)\bigr) = \lambda^k s(n,k).
\]
\end{proposition}

\begin{proof}
From $\widehat{B}(t) = \frac{\lambda^k\ln^k(1+t)}{k!}$, we obtain
\[
\widehat{B}(t) = \sum_{n\geq k} \lambda^k s(n,k)\frac{t^n}{n!}.
\]
Comparison of coefficients gives $b_n=\lambda^k s(n,k)$, which proves the assertion.
\end{proof}

An alternative proof of Proposition \ref{Ls_1} can be obtained easily from matrix decomposition and the equation $[\mathfrak{S}_{\lambda}] = [s][D_{\lambda}][S]$.

This property can be used to derive identities involving harmonic numbers, denoted $H_n$ and defined by $H_n=1+\frac{1}{2}+\cdots+\frac{1}{n}$. Recall the following identity for $n\geq 2$ (see \cite{Benjamin}):
\[
s(n,2) = (-1)^n(n-1)!H_{n-1}.
\]

Taking $k=2$ and $\lambda=2$ in the preceding proposition yields
\[
\sum_{k=2}^{n}\mathfrak{S}_{2}(n,k)(-1)^k(k-1)!H_{k-1} = 2^2(-1)^n(n-1)!H_{n-1}.
\]

Moreover, in the case $\lambda=2$, one has
\begin{equation}\label{lambda2}
\mathfrak{S}_{2}(n,k) = \frac{n!}{k!}\binom{k}{n-k}2^{2k-n}, \qquad k\leq n\leq2k.
\end{equation}

Combining these identities gives the following harmonic number identity.

\begin{corollary}
For $n\geq2$,
\[
\sum_{k=\lceil n/2\rceil}^{n}\binom{k}{n-k}2^{2k-n-2}(-1)^{n-k}\frac{H_{k-1}}{k} = \frac{H_{n-1}}{n}.
\]
\end{corollary}

To illustrate the action of the scaling Stirling transform on various sequences, Table \ref{tab3.1} presents several examples together with their exponential generating functions. Here, $\widehat{A}(t)=\sum_{n=0}^{\infty}a_n\frac{t^n}{n!}$ and $\widehat{B}(t)=\sum_{n=0}^{\infty}b_n\frac{t^n}{n!}$, where $b_n=(\mathcal{L}_\lambda a)_n$.

We now briefly define the families of numbers and polynomials listed in Table \ref{tab3.1} that have not been previously defined:
\begin{itemize}
\item Geometric (ordered Bell) numbers: $\mathcal{F}_n=\sum_{k=0}^{n} S(n,k)k!$.
\item Geometric polynomials: $w_n(x)=\sum_{k=0}^{n} S(n,k)k!x^k$.
\item Cauchy numbers of the first kind: $C_n=\sum_{k=0}^{n} \frac{s(n,k)}{k+1}$.
\item Cauchy numbers of the second kind: $\widehat{C}_n=\sum_{k=0}^{n} \frac{(-1)^k s(n,k)}{k+1}$.
\end{itemize}

\begin{table}[htbp]
\centering
\renewcommand{\arraystretch}{1.8}
\begin{tabular}{@{}llll@{}}
\toprule
$a_n$ & $\widehat{A}(t)$ & $\widehat{B}(t)$ & $b_n$ \\
\midrule
$1$ & $e^t$ & $e^{(1+t)^\lambda-1}$ & $\displaystyle\sum_{j=0}^{n} s(n,j)\lambda^j B_j$ \\[10pt]
$x^n$ & $e^{xt}$ & $e^{x((1+t)^\lambda-1)}$ & $\displaystyle\sum_{j=0}^{n} s(n,j)\lambda^j B_j(x)$ \\[10pt]
$n!$ & $\frac{1}{1-t}$ & $\frac{1}{2-(1+t)^\lambda}$ & $\displaystyle\sum_{j=0}^{n} s(n,j)\lambda^j \mathcal{F}_j$ \\[10pt]
$x^{\underline{n}}$ & $(1+t)^x$ & $(1+t)^{\lambda x}$ & $(\lambda x)^{\underline{n}}$ \\[8pt]
$s(n,k)$ & $\frac{(\ln(1+t))^{k}}{k!}$ & $\lambda^k\frac{(\ln(1+t))^{k}}{k!}$ & $\lambda^k s(n,k)$ \\[8pt]
$(-1)^n n!H_n$ & $-\frac{\ln(1+t)}{1+t}$ & $-\frac{\lambda\ln(1+t)}{(1+t)^\lambda}$ & $(-1)^n \lambda \frac{d}{d\lambda}\bigl(\prod_{j=0}^{n-1}(\lambda+j)\bigr)$ \\[8pt]
$C_n$ & $\frac{t}{\ln(1+t)}$ & $\frac{(1+t)^\lambda-1}{\lambda\ln(1+t)}$ & $\sum_{k=0}^{n}\frac{\lambda^k s(n,k)}{k+1}$ \\[8pt]
$\widehat C_n$ & $\frac{t}{(1+t)\ln(1+t)}$ & $\frac{(1+t)^\lambda-1}{\lambda(1+t)^\lambda\ln(1+t)}$ & $\sum_{k=0}^{n}\frac{(-\lambda)^k s(n,k)}{k+1}$ \\[8pt]
$w_n(x)$ & $\frac{1}{1-x(e^t-1)}$ & $\frac{1}{1-x(e^{(1+t)^\lambda-1}-1)}$ & $\sum_{k=0}^{n}\mathfrak{S}_{\lambda}(n,k)w_k(x)$ \\
\bottomrule
\end{tabular}
\caption{Examples of scaling Stirling transforms and their exponential generating functions.}
\label{tab3.1}
\end{table}

\section{Scaling Exponential Polynomials and Semigroup Action}
The scaling Stirling numbers give rise to a corresponding family of exponential polynomials. We examine their generating functions and recurrence relations, and relate them to the classical Bell polynomials.

\subsection{Generating Functions and Connection Formulas}

\begin{definition}\label{SB}
For $n\geq 0$, the \textit{scaling exponential polynomials} are defined by
\[
\mathfrak{B}_{n}^{(\lambda)}(x) = \sum_{k=0}^{n} \mathfrak{S}_{\lambda}(n,k)x^{k}.
\]
\end{definition}

The exponential generating function of these polynomials follows directly from the generating function of the scaling Stirling numbers. Note that setting $\lambda=1$ gives $\mathfrak{B}_n^{(1)}(x)=x^n$.

\begin{proposition}
The exponential generating function of the scaling exponential polynomials is given by
\[
\sum_{n=0}^{\infty}\mathfrak{B}_{n}^{(\lambda)}(x)\frac{t^{n}}{n!}
= \exp\bigl(x((1+t)^{\lambda}-1)\bigr).
\]
\end{proposition}

\begin{proof}
Using the definition of $\mathfrak{B}_{n}^{(\lambda)}(x)$, we have
\begin{align*}
\sum_{n=0}^{\infty}\mathfrak{B}_{n}^{(\lambda)}(x)\frac{t^{n}}{n!}
&= \sum_{k=0}^{\infty} x^{k} \sum_{n=k}^{\infty} \mathfrak{S}_{\lambda}(n,k) \frac{t^{n}}{n!}\\
&= \sum_{k=0}^{\infty} x^{k} \frac{\bigl((1+t)^{\lambda}-1\bigr)^{k}}{k!}\\
&= \exp\bigl(x((1+t)^{\lambda}-1)\bigr).
\end{align*}
\end{proof}

Now we give a recurrence relation for the scaling exponential polynomials.

\begin{proposition}
Let $D=\frac{d}{dx}$. For every $\lambda\in\mathbb{C}$ and $n\geq 0$, the scaling exponential polynomials satisfy the raising-operator relation
\[
\mathfrak{B}_{n+1}^{(\lambda)}(x) = \bigl[\lambda x(D+1)-n\bigr]\mathfrak{B}_n^{(\lambda)}(x).
\]
Equivalently,
\[
\mathfrak{B}_{n+1}^{(\lambda)}(x) = \lambda x\left(\mathfrak{B}_n^{(\lambda)}(x)+\frac{d}{dx}\mathfrak{B}_n^{(\lambda)}(x)\right) - n\mathfrak{B}_n^{(\lambda)}(x),
\]
with $\mathfrak{B}_0^{(\lambda)}(x)=1$.
\end{proposition}

\begin{proof}
Recall that the exponential generating function of the scaling exponential polynomials is
\[
G_\lambda(x,t) = e^{x((1+t)^\lambda-1)} = \sum_{n=0}^{\infty}\mathfrak{B}_n^{(\lambda)}(x)\frac{t^n}{n!}.
\]
Differentiation yields
\[
(1+t)\frac{\partial G_\lambda}{\partial t} = \lambda x(1+t)^\lambda G_\lambda.
\]
Since $\frac{\partial G_\lambda}{\partial x} = \bigl((1+t)^\lambda-1\bigr)G_\lambda$, we obtain
\[
(1+t)\frac{\partial G_\lambda}{\partial t} = \lambda x\left(G_\lambda+\frac{\partial G_\lambda}{\partial x}\right).
\]
Substituting the generating function and comparing coefficients of $t^n/n!$ proves the result.
\end{proof}

This recurrence is the polynomial counterpart of the triangular recurrence for the scaling Stirling numbers established in Section 2. In particular, for $x=1$, we write $\mathfrak{B}_{n}^{(\lambda)} := \mathfrak{B}_{n}^{(\lambda)}(1)$, and call these numbers the \textit{scaling exponential numbers}.

We now relate the scaling exponential polynomials to the classical exponential polynomials.

\begin{proposition}
For every $n\geq0$,
\[
\mathfrak{B}_{n}^{(\lambda)}(x) = \sum_{m=0}^{n} s(n,m)\lambda^m B_m(x).
\]
\end{proposition}

\begin{proof}
Recall that the exponential generating function of the classical single-variable exponential (Bell) polynomials is
\[
\sum_{n=0}^{\infty} B_n(x)\frac{u^n}{n!} = \exp\bigl(x(e^u-1)\bigr).
\]
Since $(1+t)^{\lambda}-1 = e^{\lambda\ln(1+t)}-1$, we obtain
\begin{align*}
\sum_{n=0}^{\infty}\mathfrak{B}_{n}^{(\lambda)}(x)\frac{t^{n}}{n!}
&= \exp\bigl(x((1+t)^{\lambda}-1)\bigr)\\
&= \exp\bigl(x(e^{\lambda\ln(1+t)}-1)\bigr)\\
&= \sum_{m=0}^{\infty} B_m(x)\frac{(\lambda\ln(1+t))^m}{m!}.
\end{align*}
Then we can write
\begin{align*}
\sum_{n=0}^{\infty}\mathfrak{B}_{n}^{(\lambda)}(x)\frac{t^{n}}{n!}
&= \sum_{m=0}^{\infty} B_m(x)\lambda^m \sum_{n=m}^{\infty} s(n,m)\frac{t^n}{n!}\\
&= \sum_{n=0}^{\infty} \left(\sum_{m=0}^{n} s(n,m)\lambda^m B_m(x)\right)\frac{t^n}{n!}.
\end{align*}
Comparing coefficients gives the statement.
\end{proof}

\begin{corollary}
For $n\ge1$ and $\lambda\ne0$, the classical Bell polynomial $B_n(x)$ is the leading coefficient of $\mathfrak{B}_n^{(\lambda)}(x)$, regarded as a polynomial in $\lambda$. More precisely,
\[
[\lambda^n]\mathfrak{B}_n^{(\lambda)}(x)=B_n(x),
\]
and consequently,
\[
\lim_{\lambda\to\infty}\lambda^{-n}\mathfrak{B}_n^{(\lambda)}(x)=B_n(x).
\]
\end{corollary}

\subsection{Semigroup Action and Operational Identities}
We then examine the action of the scaling Stirling semigroup on these polynomials and derive several structural identities, including addition formulas and differential-operator relations.

The scaling exponential polynomials provide a natural polynomial realization of the semigroup action of the scaling Stirling transforms. The following proposition shows that the transform $\mathcal{L}_{\lambda}$ maps the $\mu$-parameter family of scaling exponential polynomials to the $\lambda\mu$-parameter family.

\begin{proposition}
For $\lambda,\mu\in\mathbb{C}$,
\[
\mathcal{L}_{\lambda}\mathfrak{B}^{(\mu)}(x) = \mathfrak{B}^{(\lambda\mu)}(x).
\]
Equivalently,
\[
\sum_{k=0}^{n}\mathfrak{S}_{\lambda}(n,k)\mathfrak{B}_{k}^{(\mu)}(x) = \mathfrak{B}_{n}^{(\lambda\mu)}(x).
\]
\end{proposition}

\begin{proof}
By Definition \ref{SB} and the semigroup property, we have
\begin{align*}
\bigl(\mathcal{L}_\lambda \mathfrak{B}^{(\mu)}(x)\bigr)_n
&= \sum_{k=0}^{n} \mathfrak{S}_\lambda(n,k) \mathfrak{B}_k^{(\mu)}(x)\\
&= \sum_{j=0}^{n}\left(\sum_{k=j}^{n} \mathfrak{S}_\lambda(n,k) \mathfrak{S}_\mu(k,j)\right)x^j\\
&= \sum_{j=0}^{n} \mathfrak{S}_{\lambda\mu}(n,j)x^j\\
&= \mathfrak{B}_n^{(\lambda\mu)}(x).
\end{align*}
\end{proof}

As a consequence, scaling exponential polynomial families with different nonzero parameters are connected by the scaling Stirling transform. Indeed, for $\mu\neq0$, replacing $\lambda$ by $\lambda/\mu$ in the preceding proposition gives
\[
\sum_{k=0}^{n}\mathfrak{S}_{\lambda/\mu}(n,k)\mathfrak{B}_{k}^{(\mu)}(x) = \mathfrak{B}_{n}^{(\lambda)}(x),
\]
or equivalently $\mathcal{L}_{\lambda/\mu}\mathfrak{B}^{(\mu)}(x) = \mathfrak{B}^{(\lambda)}(x)$.

We next record several structural properties of the scaling exponential polynomials.

\begin{proposition}
For the scaling exponential polynomials $\mathfrak{B}_{n}^{(\lambda)}(x)$, the following identities hold:
\begin{equation}
\mathfrak{B}_{n}^{(\lambda)}(x+y) = \sum_{k=0}^{n}\binom{n}{k}\mathfrak{B}_{k}^{(\lambda)}(x)\mathfrak{B}_{n-k}^{(\lambda)}(y).
\label{sB1}
\end{equation}
For $\lambda\neq 0$, let $D=d/dx$. Then
\begin{equation}
q_{1/\lambda}(D)\mathfrak{B}_{n}^{(\lambda)}(x) = n\mathfrak{B}_{n-1}^{(\lambda)}(x),
\label{sB2}
\end{equation}
\begin{equation}
D\mathfrak{B}_{n}^{(\lambda)}(x) = \sum_{r=0}^{n-1}\binom{n}{r}\lambda^{\underline{n-r}}\mathfrak{B}_{r}^{(\lambda)}(x),
\label{sB3}
\end{equation}
where $\lambda^{\underline{j}} = \lambda(\lambda-1)\cdots(\lambda-j+1)$ denotes the falling factorial.
\end{proposition}

\begin{proof}
For equation \eqref{sB1}, using the exponential generating function obtained in the previous section, we have
\begin{align*}
\sum_{n=0}^{\infty}\mathfrak{B}_{n}^{(\lambda)}(x+y)\frac{t^n}{n!}
&= \exp\bigl((x+y)q_{\lambda}(t)\bigr)
= \exp\bigl(xq_{\lambda}(t)\bigr)\exp\bigl(yq_{\lambda}(t)\bigr)\\
&= \left(\sum_{k=0}^{\infty}\mathfrak{B}_{k}^{(\lambda)}(x)\frac{t^k}{k!}\right)
   \left(\sum_{j=0}^{\infty}\mathfrak{B}_{j}^{(\lambda)}(y)\frac{t^j}{j!}\right).
\end{align*}
Comparing coefficients of $t^n/n!$ yields \eqref{sB1}.

For equation \eqref{sB2}, let $G_{\lambda}(x,t) = \exp\bigl(xq_{\lambda}(t)\bigr) = \sum_{n=0}^{\infty}\mathfrak{B}_{n}^{(\lambda)}(x)\frac{t^n}{n!}$. Since $D=d/dx$, we have $D\,G_{\lambda}(x,t) = q_{\lambda}(t)G_{\lambda}(x,t)$. Therefore, for any formal power series $f$,
\[
f(D)G_{\lambda}(x,t) = f\bigl(q_{\lambda}(t)\bigr)G_{\lambda}(x,t).
\]
Taking $f=q_{1/\lambda}$ and using $\lambda\neq0$, we obtain
\[
q_{1/\lambda}(D)G_{\lambda}(x,t) = q_{1/\lambda}\bigl(q_{\lambda}(t)\bigr)G_{\lambda}(x,t).
\]
Now $q_{1/\lambda}\bigl(q_{\lambda}(t)\bigr) = \bigl(1+q_{\lambda}(t)\bigr)^{1/\lambda}-1 = t$. Hence, $q_{1/\lambda}(D)G_{\lambda}(x,t) = tG_{\lambda}(x,t)$. Thus,
\[
\sum_{n=0}^{\infty} q_{1/\lambda}(D)\mathfrak{B}_{n}^{(\lambda)}(x)\frac{t^n}{n!}
= \sum_{n=1}^{\infty} n\mathfrak{B}_{n-1}^{(\lambda)}(x)\frac{t^n}{n!}.
\]
Comparing coefficients gives equation \eqref{sB2}.

Finally, differentiating the generating function with respect to $x$ gives $D\,G_{\lambda}(x,t) = q_{\lambda}(t)G_{\lambda}(x,t)$. Since $q_{\lambda}(t) = (1+t)^{\lambda}-1 = \sum_{j=1}^{\infty}\lambda^{\underline{j}}\frac{t^j}{j!}$, we obtain
\[
\sum_{n=0}^{\infty} D\mathfrak{B}_{n}^{(\lambda)}(x)\frac{t^n}{n!}
= \left(\sum_{j=1}^{\infty}\lambda^{\underline{j}}\frac{t^j}{j!}\right)
  \left(\sum_{r=0}^{\infty}\mathfrak{B}_{r}^{(\lambda)}(x)\frac{t^r}{r!}\right).
\]
Comparing coefficients of $t^n/n!$ yields equation \eqref{sB3}.
\end{proof}

\section{Scaling Fibonacci and Lucas Polynomials}
Finally, we apply the scaling Stirling transform to the classical Fibonacci and Lucas sequences, obtaining parameter-dependent polynomial families and investigating their generating functions, recurrence relations, and convolution identities.

\begin{definition}
The \textit{scaling Fibonacci polynomials} and the \textit{scaling Lucas polynomials} are defined respectively as
\[
F_n^{(\lambda)} := (\mathcal{L}_\lambda F)_n = \sum_{k=0}^{n}\mathfrak{S}_{\lambda}(n,k)F_k,
\]
where $(F_n)_{n\geq0}$ denotes the Fibonacci sequence, defined by $F_0=0$, $F_1=1$, and $F_{n+2}=F_{n+1}+F_n$; and
\[
L_n^{(\lambda)} := (\mathcal{L}_\lambda L)_n = \sum_{k=0}^{n}\mathfrak{S}_\lambda(n,k)L_k,
\]
where $(L_n)_{n\geq0}$ denotes the Lucas sequence, defined by $L_0=2$, $L_1=1$, and $L_{n+2}=L_{n+1}+L_n$.
\end{definition}

\begin{table}[htbp]
\centering
\renewcommand{\arraystretch}{1.35}
\begin{tabular}{@{}cll@{}}
\toprule
$n$ & $F_n^{(\lambda)}$ & $L_n^{(\lambda)}$ \\
\midrule
$0$ & $0$ & $2$ \\
$1$ & $\lambda$ & $\lambda$ \\
$2$ & $\lambda(2\lambda-1)$ & $\lambda(4\lambda-1)$ \\
$3$ & $2\lambda(3\lambda^2-3\lambda+1)$ & $2\lambda(7\lambda^2-6\lambda+1)$ \\
$4$ & $\lambda(23\lambda^3-36\lambda^2+22\lambda-6)$ & $\lambda(53\lambda^3-84\lambda^2+44\lambda-6)$ \\
$5$ & $\lambda(101\lambda^4-230\lambda^3+210\lambda^2-100\lambda+24)$ & $\lambda(227\lambda^4-530\lambda^3+490\lambda^2-200\lambda+24)$ \\
\bottomrule
\end{tabular}
\caption{The first six scaling Fibonacci and Lucas polynomials.}
\label{tab5.1}
\end{table}

The classical Fibonacci sequence $(F_n)_{n\geq 0}$ is recorded as sequence A000045 in the On-Line Encyclopedia of Integer Sequences \cite{Sloane}.

Since $\mathcal{L}_1=I$, the classical Fibonacci sequence and Lucas sequence are recovered at $\lambda=1$:
\[
F_n^{(1)}=F_n, \qquad L_n^{(1)}=L_n.
\]

\begin{proposition}
For $\lambda=-1$, $\lambda=2$, and $n\geq 1$, we have
\[
X_n^{(-1)} = (-1)^n n!\sum_{k=1}^{n}\binom{n-1}{k-1}\frac{X_k}{k!}
= (-1)^n\sum_{k=1}^{n}\ell(n,k)X_k,
\]
and
\[
X_n^{(2)} = n!\sum_{k=\lceil n/2\rceil}^{n}\frac{2^{2k-n}}{k!}\binom{k}{n-k}X_k,
\]
where $X_n$ is either $F_n$ or $L_n$.
\end{proposition}

\begin{proof}
The identities for $\lambda=-1$ and $\lambda=2$ follow directly from equations \eqref{lah-1} and \eqref{lambda2}, respectively.
\end{proof}

It is easy to see that for $n=0$, we have $F_0^{(-1)}=0$ and $L_0^{(-1)}=2$.

For $n\geq1$, the polynomial $F_n^{(\lambda)}$ belongs to $\mathbb{Z}[\lambda]$ and has degree $n$ with respect to $\lambda$. Moreover, the family is compatible with the semigroup action of the scaling Stirling transforms.

\begin{proposition}
For all $\lambda,\mu\in\mathbb{C}$,
\[
\mathcal{L}_\mu X^{(\lambda)} = X^{(\lambda\mu)},
\]
where $X=X_n$ is either $F_n$ or $L_n$.
\end{proposition}

\begin{proof}
Without loss of generality, let us carry out the proof for scaled Fibonacci polynomials. Since $F^{(\lambda)}=\mathcal{L}_\lambda F$, the composition law for the scaling Stirling transforms gives
\[
\mathcal{L}_\mu F^{(\lambda)} = \mathcal{L}_\mu \mathcal{L}_\lambda F = \mathcal{L}_{\mu\lambda}F = F^{(\lambda\mu)}.
\]
\end{proof}

We now derive the exponential generating function of the scaling Fibonacci polynomials. Recall that the exponential generating function of the Fibonacci numbers is
\[
\widehat{A}(t) = \sum_{n=0}^{\infty}F_n\frac{t^n}{n!} = \frac{e^{\varphi t}-e^{\psi t}}{\sqrt{5}},
\]
where $\varphi=\frac{1+\sqrt{5}}{2}$ and $\psi=\frac{1-\sqrt{5}}{2}$.

By the generating function representation of the scaling Stirling transform, $\widehat{B}(t) = \widehat{A}\bigl(q_\lambda(t)\bigr)$, where $q_\lambda(t)=(1+t)^\lambda-1$. Consequently, the exponential generating functions of the scaling Fibonacci and Lucas polynomials are
\[
\sum_{n=0}^{\infty} F_n^{(\lambda)}\frac{t^n}{n!}
= \frac{e^{\varphi q_\lambda(t)} - e^{\psi q_\lambda(t)}}{\sqrt{5}}
\qquad\text{and}\qquad
\sum_{n=0}^{\infty} L_n^{(\lambda)}\frac{t^n}{n!}
= e^{\varphi q_\lambda(t)} + e^{\psi q_\lambda(t)},
\]
respectively. Using the generating function of the scaling exponential polynomials, $\exp\bigl(xq_\lambda(t)\bigr) = \sum_{n=0}^{\infty}\mathfrak{B}_n^{(\lambda)}(x)\frac{t^n}{n!}$, we immediately obtain a Binet-type representation.

\begin{proposition}
Scaling Fibonacci and Lucas polynomials can be written in terms of scaling exponential polynomials as
\[
F_n^{(\lambda)} = \frac{\mathfrak{B}_n^{(\lambda)}(\varphi) - \mathfrak{B}_n^{(\lambda)}(\psi)}{\sqrt{5}}
\qquad\text{and}\qquad
L_n^{(\lambda)} = \mathfrak{B}_n^{(\lambda)}(\varphi) + \mathfrak{B}_n^{(\lambda)}(\psi),
\]
respectively.
\end{proposition}

\begin{proof}
Without loss of generality, let us carry out the proof for scaled Fibonacci polynomials. From the exponential generating function above,
\begin{align*}
\sum_{n=0}^{\infty} F_n^{(\lambda)}\frac{t^n}{n!}
&= \frac{1}{\sqrt{5}}\bigl(e^{\varphi q_\lambda(t)} - e^{\psi q_\lambda(t)}\bigr)\\
&= \frac{1}{\sqrt{5}}\sum_{n=0}^{\infty}\bigl(\mathfrak{B}_n^{(\lambda)}(\varphi) - \mathfrak{B}_n^{(\lambda)}(\psi)\bigr)\frac{t^n}{n!}.
\end{align*}
Comparing coefficients yields the result.
\end{proof}

Finally, using the connection formula $\mathfrak{B}_n^{(\lambda)}(x) = \sum_{m=0}^{n} s(n,m)\lambda^m B_m(x)$, we obtain the following finite form. The Binet-type generating functions also yield a quadratic binomial convolution identity for the scaling Fibonacci and Lucas polynomials.

\begin{theorem}
For every $\lambda\in\mathbb{C}$ and $n\geq0$, we have
\[
\sum_{k=0}^{n}\binom{n}{k}
\left(L_k^{(\lambda)}L_{n-k}^{(\lambda)} - 5F_k^{(\lambda)}F_{n-k}^{(\lambda)}\right)
= 4\mathfrak{B}_n^{(\lambda)}(1).
\]
\end{theorem}

\begin{proof}
Let $q_\lambda(t)=(1+t)^\lambda-1$. By the Binet-type generating functions,
\[
\mathcal{F}_\lambda(t) = \frac{e^{\varphi q_\lambda(t)} - e^{\psi q_\lambda(t)}}{\sqrt{5}},
\qquad
\mathcal{G}_\lambda(t) = e^{\varphi q_\lambda(t)} + e^{\psi q_\lambda(t)},
\]
where $\mathcal{F}_\lambda(t)$ and $\mathcal{G}_\lambda(t)$ denote the exponential generating functions of the scaling Fibonacci and Lucas polynomials, respectively.

Since $\varphi+\psi=1$, we obtain
\begin{align*}
\mathcal{G}_\lambda(t)^2 - 5\mathcal{F}_\lambda(t)^2
&= \bigl(e^{\varphi q_\lambda(t)} + e^{\psi q_\lambda(t)}\bigr)^2
  -\bigl(e^{\varphi q_\lambda(t)} - e^{\psi q_\lambda(t)}\bigr)^2\\
&= 4e^{(\varphi+\psi)q_\lambda(t)} = 4e^{q_\lambda(t)}.
\end{align*}
Using $e^{q_\lambda(t)} = \sum_{n=0}^{\infty}\mathfrak{B}_n^{(\lambda)}(1)\frac{t^n}{n!}$ and comparing coefficients of $t^n/n!$ completes the proof.
\end{proof}

For $\lambda=1$, since $F_n^{(1)}=F_n$, $L_n^{(1)}=L_n$, and $\mathfrak{B}_n^{(1)}(1)=1$, the identity reduces to
\[
\sum_{k=0}^{n}\binom{n}{k}\bigl(L_k L_{n-k} - 5F_k F_{n-k}\bigr)=4.
\]
This identity also follows from the classical binomial convolution formulas of Church and Bicknell \cite{Church}.

\begin{corollary}
For every $n\geq0$,
\[
F_n^{(\lambda)} = \frac{1}{\sqrt{5}}\sum_{m=0}^{n} s(n,m)\lambda^m\bigl(B_m(\varphi)-B_m(\psi)\bigr),
\]
\[
L_n^{(\lambda)} = \sum_{m=0}^{n} s(n,m)\lambda^m\bigl(B_m(\varphi)+B_m(\psi)\bigr).
\]
\end{corollary}

\begin{proof}
Without loss of generality, let us carry out the proof for scaled Fibonacci polynomials. Substituting $\mathfrak{B}_n^{(\lambda)}(x) = \sum_{m=0}^{n} s(n,m)\lambda^m B_m(x)$ into the preceding Binet-type representation gives
\begin{align*}
F_n^{(\lambda)}
&= \frac{1}{\sqrt{5}}\bigl(\mathfrak{B}_n^{(\lambda)}(\varphi) - \mathfrak{B}_n^{(\lambda)}(\psi)\bigr)\\
&= \frac{1}{\sqrt{5}}\sum_{m=0}^{n} s(n,m)\lambda^m\bigl(B_m(\varphi)-B_m(\psi)\bigr),
\end{align*}
as required.
\end{proof}

\section*{Declaration of Generative AI Use}
OpenAI ChatGPT (GPT-6) was used to assist with language refinement, LaTeX formatting, reference organization, and checking mathematical expressions during manuscript preparation. The authors reviewed the AI-assisted suggestions and take full responsibility for the originality, accuracy, and integrity of the manuscript, including its mathematical results and references.

\section*{Disclosure Statement}
The authors declare that they have no competing interests.

\end{document}